\documentclass[10pt,reqno]{amsart}
\usepackage{amssymb,amsmath,bm,geometry,graphics,url,color}
\usepackage{amsfonts}
\usepackage{graphicx}
\usepackage{epsfig,multirow}
\usepackage{amscd}
\usepackage{enumerate}
\usepackage{mathrsfs}
\usepackage{xypic}
\usepackage{stmaryrd}
\usepackage{fancybox}
\usepackage{exscale,array}
\usepackage{enumitem}%
\usepackage{color,cases}
\usepackage{hyperref}
\usepackage{algorithm}
\usepackage{algorithmic}
\usepackage{verbatim}
\usepackage{amsmath}
\usepackage{supertabular}
\usepackage{array}
\usepackage{multirow}
\usepackage{booktabs}
\usepackage{threeparttable}
\usepackage{tikz-cd}

\def\pdt2{\partial_t^2}
\def\pdx2{\partial_x^2}

\def\CC{{\mathbb{C}}}

\newcommand{\bR}{{\mathbb R}}

\newcommand{\bN}{{\mathbb N}}
\newcommand{\bZ}{{\mathbb Z}}
\newcommand{\bU}{{\bf U}}

\def\eps{\varepsilon}

\renewcommand{\(}{\left(}
\renewcommand{\)}{\right)}

\newcommand{\bu}{{\bf u}}
\newcommand{\bv}{{\bf v}}
\newcommand{\bh}{{\bf h}}

\newcommand{\bw}{{\bf w}}
\newcommand{\bq}{{\bf q}}

\newcommand{\bk}{{\bf k}}

\newcommand{\UU}{{\bf U}}
\newcommand{\VV}{{\bf V}}
\newcommand{\bS}{{\bf S}}

\newcommand{\bl}{{\bf 1}}
\newcommand{\HH}{{\bf H}}
\newcommand{\EE}{{\bf E}}

\newcommand{\CU}{{\bf curl}}

\newcommand{\ba}{\mathbf{a}}

\newcommand{\bx}{\mathbf{x}}

\newcommand{\br}{{\mathbf r}}

\newcommand{\bH}{\mathbf{H}}

\newcommand{\be}{\mathbf{e}}

\newtheorem{theo}{Theorem}[section]
\newtheorem{lem}[theo]{Lemma}
\newtheorem{cor}[theo]{Corollary}
\newtheorem{rem}[theo]{Remark}
\newtheorem{defi}[theo]{Definition}

\newtheorem{prop}[theo]{Proposition}

\numberwithin{equation}{section}

\title[On Maxwell's Equations with variable permittivity]{A Helicity-Coupling Spectral Framework for Maxwell's Equations with Variable Permittivity}

\author[X.R. Zou]{Xiaorong Zou}\address{\hspace*{-12pt}X.R.~Zou: Global Market Risk Analytics, Bank of America, NYC, NY, USA}
\email{xiaorong.zou@bofa.com}

\begin{document}
\maketitle
\dedicatory{}
\begin{abstract}
We present a helicity-based spectral formulation of Maxwell's equations in isotropic media with spatially varying permittivity. A globally defined helicity basis is constructed for every wave vector, together with explicit transformation formulas relating helicity states associated with different wave vectors. To our knowledge, this provides one of the first formulations in which the coupling of Fourier modes can be expressed explicitly through geometric overlap coefficients determined by helicity transformations. For periodic dielectric media, Maxwell's equations are reduced to an infinite-dimensional linear system whose coefficients separate geometric effects from the spectral properties of the medium. In the special case of a single-frequency periodic permittivity, the problem reduces to an explicit infinite matrix operator. Through a Fourier-sine transform, this operator is shown to be equivalent to a Sturm-Liouville problem, enabling the application of classical spectral theory. We obtain eigenvalue asymptotics, modal representations of solutions, and super-polynomial convergence of spectral approximations in the regular case. At a critical parameter value, the spectrum undergoes a transition from purely discrete to purely continuous, and a corresponding continuous spectral representation is derived. The resulting framework provides a direct connection between helicity geometry, mode coupling, and spectral properties of Maxwell systems in periodic media. Finally, we establish strong convergence of the discrete spectral solutions of nearby regular media to the critical continuous spectral solution and show that finite discrete expansions can approximate the latter arbitrarily accurately. These results connect helicity-based mode coupling, singular spectral theory, and discrete approximations of critical Maxwell evolution.
\end{abstract}
\section{Introduction}
In this paper, we study the following Maxwell's equations that characterizes the propagation of electromagnetic waves in a medium with variable permittivity
\begin{subequations}\label{maxsys_general}
	\begin{numcases}%
		\,\frac{\partial \HH}{\partial t} =-\frac{1}{\mu}\CU\  \EE,\qquad \frac{\partial \EE}{\partial t} =\frac{1}{\eps}\CU\  \HH , \label{maxsys a_general}\\
		\HH(\bx,0) = H_0(\bx) ,\qquad  \EE(\bx,0) =E_0(\bx), \label{IV_general}
	\end{numcases}
\end{subequations}
where $\bx = (x_1,x_2,x_3)\in \mathbb{R}^3$, $\textbf{H}= (H_1 ,H_2 ,H_3 )^{\intercal}: \mathbb{R}^3\times
\mathbb{R}_+ \rightarrow \mathbb{R}^3$ {stands for}
magnetic field intensity,
$\textbf{E}= (E_1 ,E_2 ,E_3 )^{\intercal}: \mathbb{R}^3\times
\mathbb{R}_+ \rightarrow \mathbb{R}^3$ represents { electric field intensity}, $H_0(\bx)$ and $E_0(\bx)$ represents the initial conditions of the system,  $\mu,\eps$ are characterize the magnetic permeability and electric permittivity, respectively.  In practice,  $\mu$ is close to $1$ under Heaviside-Lorentz unit and we shall assume $\mu=1$ in this paper and Equation (\ref{maxsys a_general}) is replaced by 
\begin{eqnarray}
	\frac{\partial \HH}{\partial t} &=&-\CU\  \EE , \label{maxwell_h}\\
	\frac{\partial \EE}{\partial t} &=& \frac{1}{\eps(\bx)}\CU\  \HH , \label{maxwell_e}
\end{eqnarray}
Maxwell's equations provide the fundamental mathematical model for electromagnetic wave propagation and play a central role in optics, photonics, waveguides, metamaterials, and related areas of mathematical physics. In homogeneous media with constant material parameters, Fourier analysis diagonalizes the system and yields a complete description of plane-wave propagation. Classical treatments may be found in Jackson \cite{1Jackson} and Griffiths \cite{2Griffiths}. In media with spatially varying permittivity, however, multiplication by the dielectric profile becomes a convolution operator in Fourier space, producing interactions among infinitely many wave-number modes and leading to substantially more complicated dynamics.

Periodic dielectric media are of particular importance because they arise naturally in photonic crystals and engineered electromagnetic structures. Classical approaches based on Fourier methods, Floquet theory, and Bloch-wave analysis have produced a rich theory describing band structures, localization phenomena, and wave propagation in periodic systems; see, for example, Joannopoulos et al. \cite{6Joannopoulos}, Sakoda \cite{7Sakoda}, and Kuchment \cite{8Kuchment,9Kuchment}. These methods have been highly successful in characterizing spectral and propagation properties of periodic media. Nevertheless, the mechanism by which different Fourier modes interact is often embedded implicitly in the resulting operator formulations.

A complementary perspective arises from helicity representations of electromagnetic fields. Helicity eigenstates correspond to eigenvectors of the curl operator and naturally describe right- and left-circularly polarized electromagnetic waves. Helicity methods have been widely applied in optics, photon wave mechanics, quantum electrodynamics, and related areas; see Bialynicki-Birula \cite{5Bialynicki}, Bohmer and Downes \cite{4Bohmer}, and the references therein. In previous works \cite{zou_maxwell,12zou_maxwell}, we developed a globally defined helicity basis associated with each wave vector and derived explicit transformation formulas between helicity frames corresponding to different wave vectors. Those results provide a geometric description of the curl operator in Fourier space and establish explicit overlap relations among helicity states.

The present paper builds upon the helicity framework developed in \cite{zou_maxwell,12zou_maxwell} and applies it to Maxwell's equations with spatially varying permittivity. The resulting formulation converts the mode-coupling problem into an explicit infinite-dimensional operator whose structure is completely determined by the dielectric spectrum and helicity geometry. A distinctive feature of the resulting formulation is that it separates mode interactions into two independent components: a material component determined by the Fourier spectrum of the medium and a geometric component determined by transformations between helicity frames. This decomposition leads to an explicit coupling operator whose entries can be computed directly from the dielectric profile and the helicity geometry.

The analysis proceeds in four stages. First, we recall the helicity framework developed in \cite{zou_maxwell,12zou_maxwell} and derive the associated coupling coefficients governing interactions between different wave vectors. Second, assuming that the inverse permittivity is periodic, we expand both the electromagnetic field and the medium into Fourier series and project Maxwell's equations onto the helicity basis. This reduces the original partial differential equations to an infinite-dimensional system of coupled ordinary differential equations with time-independent coefficients. Third, for a single-frequency periodic dielectric profile, the system reduces to an explicit infinite matrix operator. Using a Fourier-sine transform, we show that this operator is unitarily equivalent to a Sturm-Liouville operator, allowing classical spectral theory to be applied. We obtain eigenvalue asymptotics, modal expansions of solutions, and super-polynomial convergence of spectral approximations in the regular case. Finally, we investigate a critical dielectric profile for which the associated Sturm-Liouville problem becomes singular. In this regime the spectrum undergoes a transition from purely discrete to purely continuous, and a corresponding continuous spectral representation is derived. We show that the critical evolution can be approximated by discrete spectral solutions of nearby regular media.

The results establish a direct connection between helicity geometry, mode coupling, and spectral theory for Maxwell systems in periodic media. To the best of our knowledge, the resulting formulation provides one of the first explicit factorizations of Maxwell mode coupling into geometric and material contributions. Beyond its application to periodic dielectric structures, the framework developed here suggests a new approach for studying spectral and propagation phenomena in a broader class of inhomogeneous electromagnetic media.

The remainder of the paper is organized as follows. Section \ref{sec:bj=0} reviews the helicity framework and associated transformation formulas developed in \cite{zou_maxwell,12zou_maxwell}. Section \ref{sect:transformMaxwell2ODE} applies this framework to Maxwell's equations and derives the corresponding infinite-dimensional coupled system. Section \ref{sect:simple_epsilon} studies the regular periodic case through its associated Sturm-Liouville operator and establishes spectral asymptotics, modal expansions, and convergence results. Section \ref{sect:singular} investigates the critical regime in which the spectrum becomes continuous,  develops the corresponding continuous spectral representation and shows that finite discrete expansions can approximate the latter arbitrarily accurately. Section 6 contains concluding remarks and directions for future research.

\section{Development of a Closed-Form  Solution to Maxwell's Equations }\label{sec:bj=0}
Throughout the paper, $\bk =(k_1,k_2, k_3)^T\in \mathbb{R}^3$ denotes a fixed vector, also called wave vector in the literature,   $V^{\bk }=e^{i\bx \cdot \bk} \mathbb{C}^3$ be the $3$-dim complex vector space generated by $e^{i\bx \cdot \bk}$. 

We now study the properties of $\CU|_{V^{\bk }}$, the restriction of $\CU$ to $V^{\bk }$.
Define
\[
\bS = [ 0, +1, -1], \quad \bl = (1,1,1)^T.
\]
Note that $\bS$ is considered as a list with order rather than a set.  To simplify the notation,  we shall not distinguish $\pm 1$ and $\pm$.  For any non zero vector $\bv \in \bR^3$, let $\hat \bv $ be the normalized vector $\bv/|\bv|$.

Define
\begin{eqnarray*}
	s_{\bk } &:=& k_1+k_2+k_3, \quad \tilde s_{\bk } = \frac{s_{\bk }}{|\bk|} \\
	{\br}_{\bk } &=& \bk \times \bl = (k_2-k_3, k_3-k_1, k_1-k_2)^T,  \quad  \tilde  {\br}_{\bk }  = \frac{{\br}_{\bk } }{|\bk|}.
\end{eqnarray*}
It is clear
\begin{equation}\label{basic_prop}
	|{\br}_{\bk }|  =\sqrt{3|\bk|^2 - s_{\bk }^2}, \quad \br_\bk \cdot \bl =\br_\bk \cdot \hat \bk = 0, \quad \hat \bk \cdot \bl = \tilde s_{\bk}.
\end{equation}
If $\br_{\bk}\neq {\bf 0}$, define 
\[
R_{\bk}=\frac{1}{|\tilde\br_k|} (\tilde s_\bk\hat k - \bl),  \quad I_{\bk} = \hat \br_{\bk}
\]
Define 
\begin{equation}\label{Fk}
	F_{\bk} = (\hat k, R_{\bk}, I_{\bk}) 
\end{equation}
By Eq (\ref{basic_prop}), we have $F_{\bk}\in O(3)$, i.e.
\begin{equation}\label{orthogonality_Fk}
	|R_{\bk}|=|I_{\bk}|=|\hat k|=1,   \quad R_{\bk}\cdot I_{\bk} = R_{\bk}\cdot \hat \bk=I_{\bk}\cdot \hat \bk = 0.
\end{equation}
\begin{rem}
\begin{enumerate}
	\item 	For any real number $c\neq 0$, 
	\begin{equation} \label{R_I_scaling}
		R_{c\bk} = R_{\bk},  \quad I_{c\bk} = sign(c) I_{\bk}
	\end{equation}
	\item 
	\begin{equation}
		F_{\bw} = F_{\bk} O(\bk, \bw),  \quad O(\bk, \bw) = F_{\bk}^T F_{\bw}
	\end{equation}
We specially calculate $O(\bk, \bw)=(o_{ij})_{1\le i,j\le 3}$ for any $\bk,\bw \in \bR^3$.  Due to Equation \eqref{R_I_scaling},  we assume $|\bk|=|\bw|=1$. Define 
\[
\Delta_{\bk} = \frac{1}{\sqrt{(3-s^2_{\bk})}},   \quad \cos \theta_{\bk, \bw} = \bk\cdot \bw
\]
\begin{eqnarray}
o_{11}&=&  \cos \theta_{\bk, \bw}, \quad o_{12}=\Delta_{\bw}(s_{\bw}\cos \theta_{\bk, \bw}-s_{\bk}), \quad o_{13} =\Delta_{\bw} (r_{\bw}\cdot\bk)    \label{o1}\\
o_{21} &=&  \Delta_{\bk}(s_{\bk}\cos \theta_{\bk, \bw}-s_{\bw}), \quad  o_{23}= \Delta_{\bk}\Delta_{\bw}(s_{\bk} \bk \cdot r_{\bw})\nonumber\\
o_{22}&=& \Delta_{\bk}\Delta_{\bw} (s_{\bk} s_{\bw} \cos \theta_{\bk, \bw} -s^2_\bk-s^2_{\bw} + 3), \label{o2}\\
o_{31} &=& \Delta_{\bk} (r_{\bk}\cdot\bw), \quad o_{32}=  \Delta_{\bk}\Delta_{\bw}(s_{\bw}\bw\cdot r_{\bk}), \quad  o_{33} = \Delta_{\bk}\Delta_{\bw}(3\cos \theta_{\bk, \bw}-s_{\bk}s_{\bw})  \label{o3}
\end{eqnarray}
\end{enumerate}
\end{rem}
We apply the limit to define $R_{\bk}$ and $I_{\bk}$ under $\bk = (k,k,k)$ for some real number $k\neq 0$ and $\br_{\bk}= {\bf 0}$. Specifically,
let $ \bk_\delta = \bk- (0,0,\delta k)$  for $\delta>0$,  we have ${\br}_{\bk_\delta } =\delta k (1, -1,0)$, and we obtain by some algebraic operations
\[
R_{\bk} =\lim_{\delta\to 0} R_{\bk_\delta} = \frac{1}{\sqrt 6}(1,1,-2), \quad I_{\bk} =\lim_{\delta\to 0} I_{\bk_\delta} = sign(k) \frac{1}{\sqrt 2} (1,-1,0).
\]
and Equations (\ref{o3}) hold as well for this special case. 

We are ready to construct a globally defined helicity basis for all wave vectors. 

\begin{theo} For a given wave vector $\bk$, Define
\begin{equation}\label{lem-eigenvalues} 
	h_{0,\bk} = \hat \bk,   \quad h_{+,\bk} = \frac{1}{\sqrt 2}(R_{\bk} -I_{\bk}i), \quad h_{-,\bk} = \frac{1}{\sqrt 2}(R_{\bk} + I_{\bk}i) = \bar h_{+,\bk}.
\end{equation}
	Let 
	\begin{equation}\label{Vk}
		H_{\bk }:=(\bh_{0,\bk}, \bh_{+,\bk},\bh_{-,\bk}), \quad H_{\bk }^{\dagger}:= \bar{H}_{\bk }^T.
	\end{equation}
	Then   
	\begin{eqnarray}
		H_{\bk } \cdot H_{\bk }^{\dagger} &=& I_3, \label{eq:normality_general}\\	
		\CU (\bh_{d,\bk} e^{i\bx \cdot \bk}) &=& d |\bk| \bh_{d, \bk} e^{i\bx \cdot \bk}, \quad d\in \bS,  \label{eq:eigen_vector_general}
	\end{eqnarray}
	So $\{{\bh}_{d,\bk}e^{i\bx \cdot \bk}\}_{d\in \bS}$ are three  eigenvectors of $\CU$ operator associated to $d |\bk|$ and $\{{\bh}_{d,\bk}\}_{d\in \bS}$ forms an orthogonal basis of $\mathbb{C}^3$. 
\end{theo}
\begin{proof} One can verify Equation \eqref{eq:normality_general} directly by using Property \eqref{o3}. By definition of $\CU$, we have
	\begin{equation}\label{cuk1}
		\CU ( e^{i\bx \cdot \bk}\bk) =0, \quad  \CU ( e^{i\bx \cdot \bk} \bl) = i {\br}_{\bk } e^{i\bx \cdot \bk},
	\end{equation}
	and
	\[
	\frac{1}{e^{i\bx \cdot \bk}}\CU ({\br}_{\bk } e^{i\bx \cdot \bk})  =   i \left( \begin{array}{c}
		s_{\bk}k_1 - \bk^2 \\
		s_{\bk}k_2 -\bk^2 \\
		s_{\bk}k_3  - \bk^2\\
	\end{array}\right),
	\]
	or equivalently
	\begin{equation}\label{curk}
		\CU ({\br}_{\bk } e^{i\bx \cdot \bk}) = i (s_{\bk } \bk - |\bk|^2 \bl)e^{i\bx \cdot \bk}.
	\end{equation}
	By Equations \eqref{cuk1} and \ref{curk}, we obtain
	\begin{equation}\label{CURI}
		\CU ({R}_{\bk } e^{i\bx \cdot \bk}) = -i |\bk| I_{\bk} e^{i\bx \cdot \bk} ,\quad \CU ({I}_{\bk } e^{i\bx \cdot \bk}) = i |\bk| R_{\bk} e^{i\bx \cdot \bk}.
	\end{equation}
 Equation \eqref{eq:eigen_vector_general} can be directly derived from \eqref{cuk1} and \eqref{CURI}.
\end{proof}
\begin{defi}  
For a given wave vector $\bk$, $H_{\bk}$ is called the helicity basis to associated $\bk$. The eigenvectors $\bh_{d,\bk} e^{i\bx \cdot \bk}$ of $\CU$ are plane-wave helicity eigenstates (or Fourier-helicity modes) of the curl operator in the literature.	
The transform matrix from $H_{\bk}$ to the helicity basis associated to $\bw$ is refereed as effective coupling matrix and denoted by $T(\bk,\bw)$.  Since both $H_{\bk}$ and $H_{\bw}$ are unitary, we have $T(\bk,\bw) = H_{\bk}^\dagger \cdot H_{\bw}$ with elements 
	\begin{equation}\label{Gds}
	T_{d,s}(\bk,\bw) =h_{d,\bk}^\dagger\cdot h_{s,\bw}
	\end{equation}
\end{defi}

One can derive an explicit expression of $T(\bk,\bw)$ by $O(\bk,\bw)$. 
\begin{equation}\label{Hk}
H_{\bk} = F_{\bk}Q 
\end{equation}
where
\begin{equation}\label{Q}
Q=\left(
\begin{array}{ccc}
	1 &  0 & 0\\
	0 & \frac{1}{\sqrt2} & \frac{1}{\sqrt2} \\
	0 & \frac{-i}{\sqrt2} & \frac{i}{\sqrt2}
\end{array}
\right).
\end{equation}
so 
\begin{equation}
T(\bk, \bw) = H^{\dagger}_{\bk} H_{\bw} = Q^{\dagger} O(\bk,\bw) Q
\end{equation}
is a unitary transform between any two helicity bases of two wave vectors $\bw,\bk$, i.e. 
\begin{equation}\label{eq:helicity_transfomr}
H_{\bw} = H_{\bk} T(\bk, \bw),  \quad  h_{d,\bk} = \sum_{s\in \bS}T_{s,d}(\bw, \bk)  h_{s,\bw}.
\end{equation}

\section{Transformation of Maxwell Equations to a homogeneous ODE system with constant coefficients}\label{sect:transformMaxwell2ODE}
In this section, we develop a Fourier-helicity representation
of Maxwell's equations in a medium with spatially varying
periodic permittivity. Using the helicity basis and the
associated geometric coupling coefficients introduced in
Section 2, we transform Maxwell's equations into an
infinite-dimensional system of linear ordinary differential
equations with time-independent coefficients. The formulation
incorporates all three helicity modes and the zero Fourier
modes, thereby providing an exact representation of the
Maxwell evolution under suitable regularity assumptions.
We further derive a second-order evolution system for the
electric Fourier-helicity coefficients and establish its
structural properties, including the closed dynamics of the
transverse modes and the reconstruction of the longitudinal
and zero electric modes. We then investigate conditions
under which the evolution preserves a fixed helicity and
identify a special invariant subsystem arising from
collinear initial excitation in a single-frequency periodic
medium. In this setting, the dynamics reduce to a second-order
abstract evolution equation governed by an explicit
infinite-dimensional matrix operator $C$. This reduction
provides the mathematical foundation for the spectral
analysis developed in the subsequent sections.

Throughout this section, 
we assume $\eps(\bx)$ is periodic with period $2\pi$ in three direction such that $1/\eps(x)>0$ has the following Fourier expansion
\begin{equation}\label{epsilon}
	\frac 1{\eps(\bx)}=\sum_{\bq \in \bZ^3}\eps_{\bq} e^{i\bq\cdot \bx}.
\end{equation}
Since $\varepsilon(x)$ is assumed $2\pi$-periodic, it is natural to seek solutions on the same periodic cell and expand them in the Fourier basis of $L^2(\mathbb T^3)$. This is the standard setting adopted in Fourier and Floquet-Bloch analysis of periodic media \cite{6Joannopoulos,8Kuchment}. By the superposition principle, we only need look for the solution with following initial condition
\begin{equation}\label{init_EH}
	E_0(\bx) = \frac{a_0^{d_0}}{|\bk_0|}    h_{d_0,\bk_0}  e^{i\bk_0\cdot \bx}, \quad  H_0(\bx)= \frac{b_0^{d_0}}{|\bk_0|}  h_{d_0,\bk_0}e^{i\bk_0\cdot \bx}.
\end{equation}
for $a^{d_0}_0, b^{d_0}_0 \in \CC$ with $d_0\in \bS$ and  $ k_0 \in \tilde\bZ^3$ with 
$\tilde \bZ^3 = \bZ^3- \{{\bf 0}\}$.

\begin{theo}\label{thm:3.1}
	Assume that the positive  $\eps(x)$ is periodic such that the Fourier series of $\frac{1}{\eps}$ is given by Equation \eqref{epsilon}.  For a given initial values of $E_0(\bx), H_0(\bx)$ defined in \eqref{init_EH}. 
	
	Assume that Equations \eqref{eq-a0}–\eqref{init_b0} admit a solution with sufficient regularity and convergence to justify the Fourier expansions and termwise differentiation.
	\begin{eqnarray}
		\dot \alpha(t) &=&  \sum_{\bw\neq {\bf 0}, s\in \bS} s \eps_{-\bw}  b_{s,\bw}(t) h_{s,\bw}, \label{eq-a0}\\
		\dot a_{d,\bk}(t)&=&|\bk|\sum_{\bw\neq {\bf 0}, s\in \bS} s  \eps_{\bk-\bw}  T_{d,s}(\bk, \bw)  b_{s,\bw}(t), \quad \bk \neq {\bf 0}, \label{eq-a}\\
		\dot {b}_{d,\bk}(t) &=& -d |\bk| a_{d,\bk}(t), \quad \dot {\beta}(t) = {\bf 0}\label{eq-b}, \\
		\alpha(0)&=& {\bf 0}, \quad	a_{d_0,\bk_0}(0) = a^{d_0}_0, \quad   a_{d,\bw}(0)=0, \quad (d,\bw) \neq (d_0,\bk_0) \label{init_a0} \\
		\beta(0) &=& {\bf 0}, \quad 	b_{d_0,\bk_0}(0) = b^{d_0}_0,\quad b_{d,\bw}(0) = 0 , \quad (d,\bw) \neq (d_0,\bk_0) \label{init_b0}.
	\end{eqnarray}

Let 
	\begin{equation} \label{ExtHxt}
		E(\bx,t)= \alpha(t) +  \sum_{\bw \neq {\bf 0}, s\in \bS}\frac{a_{s,\bw}(t)}{|\bw|} h_{s,\bw}e^{i\bw\cdot \bx}, \quad H(\bx,t) = \beta(t) + \sum_{\bw \neq {\bf 0}, s\in \bS} \frac{b_{s,\bw}(t)}{|\bw|}  h_{s,\bw}e^{i\bw\cdot \bx}.
	\end{equation}
	
Then $E(\bx,t), H(\bx,t)$  solves the Maxwell equation \eqref{maxwell_h}-\eqref{maxwell_e} such that it satisfies the initial condition 
	\begin{equation}\label{init_EH2}
		E(\bx,0) = E_0(\bx), \quad H(\bx,0) = H_0(\bx).
	\end{equation}
\end{theo}

\begin{proof} For convenience,  we define $a_{d,{\bf 0}}= b_{d,{\bf 0}} \equiv 0$. 
We first prove \eqref{maxwell_h} as follows.  By Definition \eqref{ExtHxt} and Equation \eqref{eq-b},
\begin{eqnarray}
 \frac{\partial \HH}{\partial t} &=&  \sum_{\bw \neq {\bf 0}, s\in \bS} \frac{\dot b_{s,\bw}(t)}{|\bw|}  h_{s,\bw}e^{i\bw\cdot \bx} = -\sum_{\bw \neq {\bf 0}, s\in \bS} s a_{s,\bw}(t)  h_{s,\bw}e^{i\bw\cdot \bx} = - \CU  (\EE).
\end{eqnarray}
To show  Equation \eqref{maxwell_e}, we computer $\frac{\partial \EE}{\partial t}$ and $\frac{1}{\eps(x)}\CU (H)$ respectively and verify they are equal. By Equation \eqref{eq-a0} -\eqref{eq-a}, 
\begin{eqnarray}
	\frac{\partial \EE}{\partial t} &=&\sum_{\bw\neq {\bf 0}, s\in \bS} s \eps_{-\bw}  b_{s,\bw}(t) h_{s,\bw} +  \sum_{\bw\neq {\bf 0}, \bk\neq {\bf 0}, s,p\in \bS}  p \eps_{\bw-\bk} e^{i\bw\cdot \bx}b_{p,\bk}(t) T_{s,p}(\bw, \bk)  h_{s,\bw} \nonumber\\
	&=& \sum_{\bw\neq {\bf 0}, s\in \bS} s \eps_{-\bw}  b_{s,\bw}(t) h_{s,\bw} +  \sum_{\bw\neq {\bf 0}, \bk\neq {\bf 0}, p\in \bS}p \eps_{\bw-\bk}  e^{i\bw\cdot \bx}   b_{p,\bk}(t) h_{p,\bk}, \label{eq:thm:3.1-proof-1}
\end{eqnarray}
Note that we apply helicity base transform equation \eqref{eq:helicity_transfomr} in The last step of above derivation. 
\begin{eqnarray}
\frac{1}{\eps(x)}\CU (H)&=&\sum_{\bq}\eps_{\bq} \sum_{\bw \neq {\bf 0}, s\in \bS}s b_{s,\bw}(t)  h_{s,\bw}e^{i(\bw + \bq)\cdot \bx} \nonumber\\
&=& \sum_{\bk, \bw\neq {\bf 0}, s\in \bS} s e^{i\bk \cdot \bx} \eps_{\bk -\bw} b_{s,\bw}(t) h_{s,\bw} \nonumber\\
&=&  \sum_{\bw\neq {\bf 0}, s\in \bS} s \eps_{-\bw} b_{s,\bw}(t) h_{s,\bw} + \sum_{\bk \neq {\bf 0}, \bw\neq {\bf 0}, s\in \bS} s e^{i\bw \cdot \bx} \eps_{\bw -\bk} b_{s,\bk}(t) h_{s,\bk}. \label{eq:thm:3.1-proof-2}
\end{eqnarray}
Equation \eqref{maxwell_e}  follows from Equation \eqref{eq:thm:3.1-proof-1} and \eqref{eq:thm:3.1-proof-2}. The required initial condition is automatically satisfied by the design of initial condition of ODE \eqref{init_a0}-\eqref{init_b0}. 
\end{proof}
One can convert the first order linear ODE \eqref{eq-a}-\eqref{eq-b} into a second order linear ODE of $a_{d,\bw}$ as follows. 
\begin{rem}
	\begin{enumerate}
		\item The longitudinal coefficients $a_{0,\bk}$ are driven by the transverse coefficients $a_{\pm,\bw}$, but do not contribute to the right-hand side of the second-order system. Consequently, the transverse subsystem is closed, while the longitudinal electric coefficients can be recovered from its solution.
		\item  The initial condition \eqref{init_EH2} is in a single complex Fourier mode. If we select an real initial condition such as  $E^r_0(\bx) =\frac12 (E_0(\bx)+\bar E_0(\bx)), H^r_0(\bx) = \frac12 (H_0(\bx)+\bar H_0(\bx))$, and assume that $\eps(\bx)$ is real,  then we have
		\begin{equation}
			a_{d,-\bw}(t) = \begin{cases}
				\bar{a}_{d,\bw}(t),  &  d\neq 0 \\
				-\bar{a}_{d,\bw}(t),  &  d = 0
			\end{cases} \qquad
			\quad b_{d,-\bw}(t) = \begin{cases}
				\bar{b}_{d,\bw}(t),  &  d\neq 0 \\
				-\bar{b}_{d,\bw}(t),  &  d = 0
			\end{cases}
		\end{equation}
	\end{enumerate}
\end{rem}

\begin{cor}\label{cor:3.3}
Let 
\begin{equation}\label{M}
	M^{\eps}_{d,s}(\bk, \bw) = \eps_{\bk-\bw}T_{d,s}(\bk, \bw).
\end{equation}
Assume that $\{a_{d,\bk}\}_{{\bf 0}\neq  \bk \in \bZ^3}$ solves following ODE  
	\begin{eqnarray}
	\ddot \alpha(t)&=&-\sum_{s\neq 0, \bw \neq {\bf 0}} \eps_{-\bw} |\bw| a_{s,\bw}(t) h_{s,\bw}, \label{ddalpha}\\
	 \ddot a_{d,\bk}(t) &=& -|\bk|\sum_{\bw \neq {\bf 0}, s\neq 0 } |\bw|  M^{\eps}_{d,s}(\bk, \bw) a_{s,\bw}(t), \quad \bk \neq {\bf 0}, \label{ddota}
\end{eqnarray}
with the initial conditions \eqref{init_a0} and 
\begin{eqnarray}
	\dot \alpha(0)&=& \sum_{\bw\neq {\bf 0}, s\in \bS} s \eps_{-\bw} b_{s,\bw}(0) h_{s,\bw},	\label{init_adot_alpha}\\
	\dot a_{d,\bk}(0)  &=& |\bk|\sum_{\bw\neq {\bf 0}, s\in \bS} s   M^{\eps}_{d,s}(\bk, \bw)  b_{s,\bw}(0), \quad \bk\neq {\bf 0}. \label{init_adot}
\end{eqnarray}
Let $b_{d,\bk}$ be the unique solution of ODE \eqref{eq-b} with initial condition \eqref{init_b0}.  Then the $(E(\bx,t), H(\bx,t))$ defined by \eqref{ExtHxt} solves the Maxwell equation \eqref{maxwell_h}-\eqref{maxwell_e} such that it satisfies the initial condition \eqref{init_EH2}.
\end{cor}
The coefficients $M^{\eps}_{d,s}(\bk, \bw)$ describe the geometric overlap between helicity states associated with different wave vectors and determine the coupling between Fourier-helicity modes in Maxwell's equations. We summarize their properties as follows. 
\begin{prop}\label{prop-Gsd}
	\begin{enumerate}
		\item Since $\eps(x)$ is real,  we have $\eps_{\bk-\bw}=\bar \eps_{\bw-\bk}$,  and therefore 
		\begin{equation}
			M^{\eps}_{d,s}(\bk, \bw) = \overline { M^{\eps}_{s,d}(\bw, \bk)},  \quad d,s\in \bS, \bk, \bw \neq {\bf 0}.
		\end{equation}
		Thus, the complete coupling matrix $M^{(\varepsilon)}$ is Hermitian on the combined indices $(d,k)$, under the usual boundedness assumptions.
		\item If $\eps=1/\eps_0$ is constant,  
		\begin{equation}\label{M-prop-const}
			M^{(\eps)}_{d,s}(\bk, \bw) =  \eps_0  \delta_{\bk, \bw} \delta_{d,s}.
		\end{equation}
		\item if $\frac{1}{\eps(\bx)} = \frac{1}{\eps_1(\bx)} + \frac{1}{\eps_2(\bx)}$, then 
		\begin{equation}\label{M-prop-linear}
			M^{(\eps)}_{d,s}(\bk, \bw)  = M^{(\eps_1)}_{d,s}(\bk, \bw) + M^{(\eps_2)}_{d,s}(\bk, \bw)
		\end{equation}
		\item For $\delta\neq 0$,
		\begin{equation}\label{M-prop-scaling}
			M^{(\eps/\delta)}_{d,s}(\bk, \bw)  = \delta M^{(\eps)}_{d,s}(\bk, \bw)
		\end{equation}
		
		\item We assume $1/\eps(\bx)$ is small perturbation from a constant $\eps_0$
		\begin{equation}
			1/\eps(\bx) = \eps_0 + \delta/\tilde{\eps}= \eps_0 + \delta\sum_{\bq \in \bZ^3}\tilde\eps_{\bq} e^{i\bq\cdot \bx} 
		\end{equation}
		By the linearity of the coupling coefficients,,  we have
		\begin{equation}
			M^{(\eps)}_{d,s}(\bk, \bw) = \eps_0 \delta_{\bk, \bw} \delta_{d,s} + \delta  M^{(\tilde\eps)}_{d,s}(\bk, \bw)  
		\end{equation}
		This is analogous to perturbation theory in quantum mechanics.
	\end{enumerate}
\end{prop}
The transverse subsystem in Corollary \ref{cor:3.3} can be formulated
abstractly as
\begin{equation}
	\ddot{\ba}_T(t)=-L\ba_T(t),
\end{equation}
where $L$ is the nonnegative self-adjoint operator associated with the quadratic form determined by the Fourier-helicity coupling coefficients.
Under suitable positivity and regularity assumptions on
the permittivity, the solution admits the spectral representation
\begin{equation}
	\ba_T(t) = \cos(t\sqrt{L})\ba_T(0) + L^{-1/2}\sin(t\sqrt{L})\dot{\ba}_T(0).
\end{equation}
An explicit characterization of the spectrum of $L$,
however, is generally difficult.  In the rest of paper, we restrict our attention to the specific solutions of Equation \ref{ddota} where  non-zero $a_{d,\bw}$ remains same helicity mode as appeared in the initial conditions determined by initial conditions \eqref{init_a0} and \eqref{init_adot}.  To be specific, for a fixed $d_0\in\{+1,-1\}$, the solution $\{a_{d,\bk}(t)\}_{d\in \bS, \bk\neq {\bk 0}}$ of ODE \ref{ddota}, \eqref{init_a0} and \eqref{init_adot} is called ``helicity invariant" if 
\begin{equation}\label{eq:single_helicity_initial}
	a_{d,\bk}(0)=\dot a_{d,\bk}(0)=0, \qquad (d, \bw) \neq (d_0, n\bk_0) \quad \mbox{for some $n\in \bN$}.
\end{equation}
The following theorem \ref{theo:helicity_reduction} shows that the solution 
is helicity invariant when $\eps$ has a simple real Fourier expansion whose period is aligned with the period of the initial condition. The special structure of the operator $C$ allows us to apply Sturm--Liouville theory and obtain a more detailed spectral description of the corresponding Maxwell solutions in next two sections. 
\begin{theo}\label{theo:helicity_reduction}
Let $\{a_{d,\bk}\}_{{\bf 0}\neq  \bk \in \bZ^3}$ be as in Corollary \eqref{cor:3.3}.  
Assume that $\frac{1}{\eps(\bx)}$ is real and can be expanded by Fourier series
\begin{equation}\label{eq:collinear_permittivity}
	\frac{1}{\eps(\bx)} = 1+\eps_1 \left(e^{i\hat\bk\cdot\bx} +e^{-i\hat\bk\cdot\bx}\right),
\end{equation}
with $\eps_1\in (-\frac12, \frac12)$ and $\hat\bk\in\bZ^3\setminus\{{\bf 0}\}$. In addition, assume that the initial condition \eqref{init_EH} has
\begin{equation}\label{eq:collinear_initial}
	\bk_0=\hat\bk, \qquad d_0 \in \{+, -\}.
\end{equation}
Let $\ba = (a_1(t), a_2(t), \dots,)^T$ solve the following   
\begin{eqnarray}
	\ddot a_j(t)&=&-|\bk_0|^2\left[j^2a_j(t)+\eps_1j(j-1)a_{j-1}(t)+\eps_1j(j+1)a_{j+1}(t)\right], \label{eq:collinear_second_order}\\
	\quad  a_j(0) &=&  a_{d_0, j \bk_0}(0),  \quad \dot a_j(0) = \dot a_{d_0, j \bk_0}(0)
\end{eqnarray}
where $a_0(t)=0$, or equivalently 
\begin{eqnarray}\label{eq:collinear_C}
	\ddot\ba(t)=-|\bk_0|^2C\ba(t), \quad  a_j(0) =  a_{d_0, j \bk_0}(0),  \quad \dot a_j(0) = \dot a_{d_0, j \bk_0}(0)
\end{eqnarray}
with
\begin{equation}\label{eq:C_definition}
	C_{j,j}=j^2,\qquad C_{j,j+1}=C_{j+1,j} =\eps_1j(j+1),  \quad j\ge 1.
\end{equation}. 
Then 
\begin{equation}\label{eq:collinear_a_j}
a_{d_0, j\bk_0}(t) =a_j(t), \qquad a_{d,\bw} = 0  \quad  \mbox {if $(d,\bw)\neq (d_0, j\bk_0)$}
\end{equation}
\end{theo}

\begin{proof}
We only need to show that  $a_{d,\bw}$ defined by Equation \eqref{eq:collinear_a_j} meet Equation \eqref{ddota} and the concluson follows from the uniqueness of solution.  First, 
\begin{eqnarray*}
\ddot a_{d_0, j\bk_0}(t) &=&  -j|\bk_0|\sum_{\bw \neq {\bf 0}, s\neq 0 } |\bw|  M^{\eps}_{d_0,s}(j\bk_0, \bw) a_{s,\bw}(t),  \quad \mbox{By Eq. \eqref{ddota}} \\
&=&  -j|\bk_0|\sum_{\bw \neq {\bf 0}, \bw = n\bk_0, n\in \bN } n|\bk_0|  M^{\eps}_{d_0,d_0}(j\bk_0, n\bk_0) a_{d_0,n\bk_0}(t), \quad  \mbox{By def. \eqref{eq:collinear_a_j}} \\
&=&  -j|\bk_0|\sum_{\bw \neq {\bf 0}, \bw = n\bk_0, n\in \bN } n|\bk_0| q_{(j-n)\bk_0} a_{d_0,n\bk_0}(t),  \quad  \mbox{By def. \eqref{eq:normality_general}} \\
&=&  -j|\bk_0|^2 (\eps_1(j+1)a_{d_0, (j+1)\bk_0}  +ja_{d_0, j\bk_0} + \eps_1(j-1)a_{d_0, (j-1)\bk_0}), \quad   \mbox{By Eq. \eqref{eq:collinear_permittivity}} 
\end{eqnarray*}
which recovers Equation \eqref{eq:collinear_second_order}.  
Similarly,  for $(d,\bw)\neq (d_0, j\bk_0)$,  
\begin{eqnarray*}
\ddot a_{d, j\bk}(t)&& - |\bk|\sum_{\bw \neq {\bf 0}, s\neq 0 } |\bw|  M^{\eps}_{d,s}(\bk, \bw)  a_{s,\bw}(t) \\
&=& -|\bk|\sum_{\bw = n\bk_0, d_0 } |\bw|  M^{\eps}_{d,d_0}(\bk, n\bk_0) a_{d_0,n\bk_0}(t)= 0.
\end{eqnarray*}
The last step is due to $M^{\eps}_{d,d_0}(\bk, n\bk_0)=q_{\bk-n\bk_0} T_{d,d_0}(\bk, n\bk_0)=0$ since either  $T_{d,d_0}(\bk, n\bk_0)=0$ when $\bk = m\bk_0$ with $d\neq d_0$, or $q_{\bk-n\bk_0}=0$ otherwise. 
Similar argument can be applied to show the initial condition $a_{d, j\bk}(0) = \dot a_{d, j\bk}(0)=0$, which implies that  $a_{d, j\bk}(t)\equiv 0$. 
\end{proof}
\begin{rem}\label{rem:extend_col-linear_condition}
One can show that $a_{d,\bw}(t)$ is helicity invariant if the requirement for col-linear initial in Equation \ref{eq:collinear_initial} generalized to $\bk_0 = n \hat\bk$ for some $n\in Z$.   
\end{rem}


\section{Maxwell's equation  with a regular periodic $\eps$}\label{sect:simple_epsilon}
In Section \ref{sect:transformMaxwell2ODE}, we established that, for a single-frequency
periodic medium with collinear initial excitation, Maxwell's
equations admit an invariant Fourier-helicity subsystem
whose evolution is governed by $\ddot{\ba}(t)=-|\hat\bk|^2 C\ba(t)$, where the infinite-dimensional matrix $C$ is defined in Equation \eqref{eq:C_definition}.
Without loss of generality, we take $|\hat\bk|=1$
in the following analysis and above equation is reduced to
\begin{equation}\label{aAB}
	\ddot{\ba}(t)=-C\ba(t).
\end{equation}
In this section, we investigate the spectral properties
of $C$ in the regular case $|\eps_1|<1/2$.
Using the Fourier-sine transform, we establish the
unitary equivalence between $C$ and a regular
Sturm--Liouville operator on a finite interval.
We then derive eigenvalue asymptotics and construct
a discrete spectral representation for solutions of
the corresponding second-order evolution equation.
Finally, we establish convergence estimates for
finite-mode spectral approximations.
We start with the following proposition to set the stage for further analysis in this section. 
\begin{prop}\label{prop_4_2}
	Define the Fourier-sine transform \[ F:\ell^2(\mathbb N)\to L^2((0,\pi), dx), \qquad (F \bu)(x) = \sqrt{\frac{2}{\pi}}\sum_{j=1}^{\infty}u_j\sin(jx). \] 
	Then $F:\ell^2(\mathbb N)\to L^2((0,\pi), dx)$
	is unitary. 
	Moreover, under $F$, the matrix operator $C$ defined by Equation \eqref{eq:C_definition} is unitarily equivalent to the Sturm--Liouville operator 
	\begin{equation}\label{L}
		L^x=-\frac{d}{dx}\Bigl(p(x)\frac{d}{dx}\Bigr), \qquad p(x)=1+2\varepsilon_1\cos x, 
	\end{equation} 
	acting on $L^2((0,\pi), dx)$ with domain 
	\[ D(L) = \Bigl\{ f\in H_0^1(0,\pi): (pf')'\in L^2((0,\pi), dx) \Bigr\}. \] 
	Consequently, $C$ is self-adjoint with compact resolvent.
\end{prop}
\begin{proof}The family $\Bigl\{ \sqrt{\frac2\pi}\sin(nx) \Bigr\}_{n\ge 1}$ forms a complete orthonormal basis of $L^2((0,\pi), dx)$ \cite[Chapter~2]{CourantHilbert}. For $\bu=(u_1,u_2,\dots)^T$, let 
	\begin{equation}\label{F}
		u(x) := (F u)(x) = \sqrt{\frac2{\pi}}\sum_{j=1}^{\infty}u_j\sin(jx). 
	\end{equation}
	Assume that $\bu $ is an eigenvector assoicated to $\lambda$, i.e. $C\bu = \lambda \bu$. In component form, 
	\begin{equation} \label{componentform}
		\varepsilon_1 j(j+1)u_{j+1} + (j^2-\lambda)u_j + \varepsilon_1 j(j-1)u_{j-1} = 0.  \quad j\ge 1.
	\end{equation} 	
	Since $\cos x\,\sin(jx) = \frac12\bigl( \sin((j+1)x)+\sin((j-1)x) \bigr)$, a direct computation shows that 
	\begin{equation}
		C\bu=\lambda \bu  \quad \mbox{if and only if} \quad L^x(u(x)) = \lambda u(x).
	\end{equation}
Since $|\varepsilon_1|<1/2$, $ p(x)\ge 1-2|\varepsilon_1|>0 $ on $[0,\pi]$. Hence $L^x$ is a regular Sturm--Liouville operator with Dirichlet boundary conditions. By the classical theory of regular Sturm--Liouville operators (see \cite[Chapters~2--3]{Zettl}), $L^x$ is strictly positive and self-adjoint  on $L^2((0,\pi), dx)$ and possesses compact resolvent. Since $C$ is unitarily equivalent to $F$, the same properties hold for $C$.
\end{proof}
\begin{prop}\label{normal_spectrum}
	The spectral $\{\lambda_n\}_{n\ge 1}$ of $C$ can be represented by 
	\begin{equation} \label{lambda_n}
		\lambda_n = \left( \frac{n\pi}{T} \right)^2 + O(1), \qquad n\to\infty. 
	\end{equation}
where 
\begin{equation}\label{T}
	T = \int_0^{\pi} \frac{ds} {\sqrt{p(s)}}. 
\end{equation}

\end{prop}
\begin{proof}
	By Proposition \ref{prop_4_2}, the spectral asymptotics of $C$ coincide with those of $L$. We now apply the following Liouville Transform 
	\begin{equation}\label{Liouville_Transform}
		y = \int_0^x \frac{ds} {\sqrt{p(s)}},
	\end{equation}
	to simplify 
	\begin{equation}\label{L^xf}
		L^x(f(x)) = \lambda f(x).
	\end{equation} 
	The interval $[0,\pi]$ is mapped onto $[0,T]$. 
	Define $G:  L^2((0,\pi), dx)\to L^2((0,T), dy)$ by
	\begin{equation}\label{G}
		G(f(x)) = m(y) f(x(y)),  \quad   m(y):=p(x(y))^{1/4}. 
	\end{equation}
	Equation \eqref{L} becomes 
	\begin{equation}\label{Schr} 
		-g_{yy} + V(y) g = \lambda g, \quad g(0)=g(T)=0. 
	\end{equation}
	where
	\begin{equation}\label{V}
		V(y) = \frac{m_{yy}}{m}=-\frac{\eps_1}2 \cos x(y) -\frac{\eps_1^2 \sin^2x(y)}{4(1+2\eps_1\cos x(y))}
	\end{equation} 
	By classical eigenvalue asymptotics for regular Sturm--Liouville operators (see \cite[Chapter~3]{Zettl}),  we obtain Estimation \eqref{lambda_n}.
\end{proof}
We are going to apply the struture of spectrum $C$ described in Proposition \ref{normal_spectrum} to formulate the solution of ODE \eqref{aAB}. 
\begin{theo}\label{theo:4.4}
Let $\ba(t)=(a_1(t), a_2(t), \dots)$ be a desired solution of Equation \eqref{aAB},
and $\bu^n=(u^n_1, u^n_2, \dots)^T$ be the normalized eigenvector of $C$ associated to the $n$ th eigenvalue $\lambda_n$ by Equation \eqref{lambda_n} with $T$ is defined by Equation \eqref{T}. Let 
\begin{equation}\label{cd}
	c_n=\langle \bu^{(n)}, a(0)\rangle, \quad d_n=\langle \bu^{(n)}, \dot a(0)\rangle.
\end{equation}
Then
\begin{equation}\label{a_t_discrete}
	a(t) = \sum_{n\ge1} \left( c_n\cos(\sqrt{\lambda_n}t) + \frac{d_n}{\sqrt{\lambda_n}} \sin(\sqrt{\lambda_n}t) \right) \bu^{(n)}. 
\end{equation}
\end{theo}
\begin{proof}
	Define 
	\begin{equation}\label{U}
		\bU^n(t) = \bu^n e^{-i \sqrt{\lambda_n} t},  \quad \VV^n(t) = \bu^n e^{i \sqrt{\lambda_n} t},  
	\end{equation}
	It is clear that
	\[
	\ddot \UU^n (t) = -\lambda_n \UU^n = -C \UU^n,  \quad \ddot \VV^n (t) = -\lambda_n \VV^n = -C \VV^n
	\]
	which implies that $\bU^n(t)$ and $\VV^n(t)$ solves Equation \eqref{aAB}.
	
	By Proposition \ref{prop_4_2}, $C$ is self-adjoint with compact resolvent. Hence, by the spectral theorem for self-adjoint operators with compact resolvent \cite{Reed}, its eigenvectors $\{u^{(n)}\}_{n\ge 1}$ form a complete orthonormal basis of $l^2$.  So we can express $a(t)$ as follows.
	\begin{equation}\label{at_regular} 
		a(t) = \sum_{n=1}^{\infty} \Bigl( \alpha_n U^{(n)}(t) + \beta_n V^{(n)}(t) \Bigr) 
	\end{equation}
	Evaluating the expansion at $t=0$ gives 
	\[ a(0) = \sum_{n=1}^{\infty} (\alpha_n+\beta_n)u^{(n)}=a^0= \sum_{n=1}^{\infty} c_n u^{(n)}. \] 
	Differentiating the series at $t=0$, we obtain 
	\begin{equation}\label{derivation_a}
		\dot a(0) = \sum_{n=1}^{\infty} i\sqrt{\lambda_n} (\beta_n-\alpha_n) u^{(n)} =v_0 = \sum_{n=1}^{\infty} d_n u^{(n)}.
	\end{equation}
	which implies Equation \eqref{alpha_beta}
	\begin{equation}\label{alpha_beta}
		\alpha_n = \frac12 
		\left( c_n + i\,\frac{d_n}{\sqrt{\lambda_n}} \right),\quad \beta_n = \frac12 \left( c_n - i\,\frac{d_n}{\sqrt{\lambda_n}} \right),
	\end{equation}
	which implies Equation \eqref{a_t_discrete}. 
\end{proof}
\begin{rem}
	Equation \eqref{derivation_a} is obtained by differentiating terms of series, which can be justified 
	by super-polynomial convergence  of $a(t)$ in Subsection \ref{Super-polynomial convergence of spectral truncation}.
\end{rem}
\begin{cor}\label{cor_normal}
	Under the initial conditions \eqref{init_a0} and \eqref{init_adot}, i.e.
	\[
	a^0=a(0)=a_0^d e_1, \quad v^{0}=\dot a(0)= d b_0^d (e_1+2\epsilon_1 e_2),
	\]
	we have 
	\[ c_n = a_0^d\,u^{(n)}_1, \quad  d_n = d\,b_0^d \Bigl( u^{(n)}_1 + 2\epsilon_1 u^{(n)}_2 \Bigr). 
	\] 
	Therefore 
	\[ 
	\alpha_n = \frac12 \left[ a_0^d\,u^{(n)}_1 + i\,d\,b_0^d \frac{ u^{(n)}_1+2\epsilon_1u^{(n)}_2 } {\sqrt{\lambda_n}} \right], \quad  \beta_n = \frac12 \left[ a_0^d\,u^{(n)}_1 - i\,d\,b_0^d \frac{ u^{(n)}_1+2\epsilon_1u^{(n)}_2 } {\sqrt{\lambda_n}} \right]. \] 
\end{cor}

Corollary \ref{cor_normal} shows that the solution only depends on first two components of eigenvectors $\bu^{(n)}$.  For other initial values with finite Fourier modes,  the relevant solution depends on finite components of eigenvectors $\bu^{n}$.  This is useful for numerical approximation discussed in Theorem \ref{Super-polynomial convergence of spectral truncation} below

\begin{theo}\label{Super-polynomial convergence of spectral truncation}
	Follow the notations in Theorem \ref{theo:4.4}. Define 
	\[
	D(C^m) = \{u \in l^2 |C^m(u)\in l^2\},  \quad D(C^\infty) = \cap_{m\in \bN} D(C^m), \quad m\in \bN.
	\]
	and the $N$-mode approximation and the remainder
	\[ 
	\ba_N(t) = \sum_{n=1}^{N} \left( c_n\cos(\sqrt{\lambda_n}t) + \frac{d_n}{\sqrt{\lambda_n}} \sin(\sqrt{\lambda_n}t) \right) u^{(n)}, 
	\quad  R_N(t) = \ba(t)-\ba_N(t). 
	\] 
	Assume that $\ba(0),\dot\ba(0)\in D(C^m)$ for some integer $m\ge1$. Then there exists a constant $K>0$ such that 
	\begin{equation}\label{regular_approximation}
		\sup_{t\in\mathbb R} \|R_N(t)\|_{\ell^2} \le K N^{-(2m-\frac12)}. 
	\end{equation} 
	In particular, if $\ba(0),\dot\ba(0)\in D(C^\infty)$ then 
	\[
	\|R_N(t)\|_{\ell^2} = O(N^{-M}) 
	\]
	for every $M>0$, consequently the spectral expansion converges super-polynomially fast. 
\end{theo} 
\begin{proof} By orthonormality of eigenbasis, 
	\[ \|R_N(t)\|_{\ell^2}^2 = \sum_{n>N} \left| c_n\cos(\sqrt{\lambda_n}t) + \frac{d_n}{\sqrt{\lambda_n}} \sin(\sqrt{\lambda_n}t) \right|^2 \le
	2\sum_{n>N}|c_n|^2 + 2\sum_{n>N} \frac{|d_n|^2}{\lambda_n}
	\] 
	Since $\ba^0\in D(C^m)$, by Proposition  \ref{prop_4_2}, $C$ is self-adjoint with compact resolvent. Hence the spectral theorem applies.
	\[ 
	\lambda_n^{2m}|c_n|^2 \le \sum_{k\ge1} \lambda_k^{2m}|c_k|^2 = \|C^m \ba(0)\|_{\ell^2}^2 < \infty. 
	\] 
	Similarly, 
	\[ 
	\lambda_n^{2m}|d_n|^2 \le \sum_{k\ge1} \lambda_k^{2m}|d_k
	|^2 = \|C^m \dot\ba(0) \|_{\ell^2}^2 < \infty. 
	\] 
	Consequently
	\[ |c_n|^2 \le K\,\lambda_n^{-2m}, \qquad |d_n|^2 \le K\,\lambda_n^{-2m} \] 
	for a suitable constant $K$. By Equation \eqref{lambda_n},  
	\[
	\|R_N(t)\|_{\ell^2}^2 \le K \sum_{n>N} n^{-4m} = O \left( N^{-(4m-1)} \right),
	\]
	which implies Estimation \eqref{regular_approximation}.
	The super-polynomial estimate follows immediately by letting $m$ be arbitrarily large. 
\end{proof}
\begin{cor}
	Since $C$ maps finite-support sequences to finite-support sequences, repeated application of $C$ preserves finite support. Consequently, these vectors belong to $D(C^\infty)$ and the spectral representation of a solution of \eqref{aAB} with finite support initial conditions (e.g. Equations \eqref{init_a0}-\eqref{init_b0}) converges super-polynomially fast.
\end{cor}
\section{Maxwell's equation  with a singularity on $\eps$}\label{sect:singular}
In Section \ref{sect:simple_epsilon}, we studied the
spectral properties of $C$ under the regularity
condition $|\eps_1|<1/2$. In this regime, the associated
Sturm--Liouville operator has a strictly positive
coefficient on a finite interval and possesses a
purely discrete spectrum.

In this section, we investigate the critical case
$\eps_1=1/2$ and  $p(x)=1+\cos x$ vanishes at $x=\pi$. The corresponding Sturm--Liouville problem becomes singular, and its spectral structure differs fundamentally from that of the regular case.

We first establish the spectral properties of the
critical operator, including the absence of discrete
eigenvalues and the characterization of its continuous
spectrum. We then apply the Liouville transformation
to obtain a half-line Schr\"odinger operator with
a P\"oschl--Teller potential.
Using scattering-normalized generalized eigenfunctions,
we construct an explicit unitary spectral transform
that diagonalizes $C$ and derive the corresponding
continuous spectral representation of its evolution.

\subsection{The properties of the spectrum $\sigma (L^x)$ of the operator $L^x$}
In this subsection,  we study the spectrum $\sigma (L^x)$ of the operator $L^x$ with the conclusion that $\sigma (L^x)=[\frac18, \infty)$ as claimed in Theorem \ref{theorem_spectrum_singular}.

We first show  in Lemma  \ref{Endpoint classification} that $\pi$ is a limit-point, i.e. there are at most one solution in $L^2$ near the end point,  hence no boundary condition is required at $x=\pi$ \cite[Chapter 10]{Zettl}.
\begin{lem}\label{Endpoint classification} 
	For $\eps_1=\frac12$, $x=\pi$ is a limit-point endpoint of Sturm--Liouville problem \eqref{L^xf} and one boundary condition is required, namely $F(0)=0$. Consequently, the resulting Sturm--Liouville operator is self-adjoint.  
\end{lem}
\begin{proof}	
	Let $t=\pi-x$.Then $p(x)=\frac{t^2}{2}+O(t^4)$. By Weyl's alternative, endpoint classification is independent of the spectral parameter \cite{Zettl}. Hence it suffices to study the equation corresponding to $\lambda=0$. Consider 
	\begin{equation}\label{temp_1_v6} 
		-(pF')'=0. 
	\end{equation} 
	Integrating once gives $p(x)F'(x)=C$, we have $F(x) = c_1+ c_2\int^x \frac{ds}{p(s)}$.
	Since $\frac1{p(s)} \sim \frac2{(\pi-s)^2}$, we obtain two asymptotic solutions 
	\[ F_1(x)\sim 1, \qquad F_2(x)\sim \frac1{\pi-x}. \] 
	Since $F_1\in L^2((0,\pi), dx)$, $F_2\notin L^2((0,\pi), dx)$, the endpoint $x=\pi$ is limit-point
	according to Weyl's endpoint classification \cite[Chapter~10]{Zettl}. Consequently, no boundary condition is required at $x=\pi$. Imposing the single condition $F(0)=0$ at the regular endpoint $x=0$ determines a self-adjoint realization
	of $L^x$.
\end{proof}
We now simplify Equation \eqref{Schr}  as follows.
\begin{lem}\label{lem_H^yg}
	Equation \eqref{L^xf} is reduced to the following Sch\"odinger equation.
	\begin{equation}\label{H^yg} 
		\bH^y g = \lambda g. \quad H^y = -\frac{d^2}{dy^2} + \left( \frac18 - \frac38 \operatorname{sech}^2 \frac{y}{\sqrt2} \right)
	\end{equation}	
	More specifically,  $f(x)$ is a solution of Equation \eqref{L^xf} if and only if $g(y)=m(y)f(x(y))$ is the solution of Equation \eqref{H^yg}, where $x,y$ are linked by
	\begin{equation}\label{cosxy2} 
		\cos\frac{x}2 = \operatorname{sech} \left( \frac{y}{\sqrt2} \right), \quad 0\le x <\pi
	\end{equation}
\end{lem}
\begin{proof}
	We shall follow the notations used in Proposition \ref{prop_4_2}.  With $\eps_1=1/2$, Liouville transform \eqref{Liouville_Transform} is reduced to 
	\begin{equation}\label{Liouville transform}
		y = \int_0^x \frac{ds}{\sqrt{p(s)}}=\int_0^x \frac{ds}{\sqrt2\cos(s/2)}=\sqrt2 \log \left( \sec\frac{x}{2} + \tan\frac{x}{2} \right).  \quad 0\le x<\pi
	\end{equation}
	Equivalently, $\sec\frac{x}{2} + \tan\frac{x}{2} = e^{y/\sqrt2}$. 
	Using $(\sec u+\tan u)(\sec u-\tan u)=1$,
	it follows that $\sec\frac{x(y)}{2} = \cosh\frac{y}{\sqrt2}$, or equivalently, Equation  \eqref{cosxy2}.
	It is clear that the finite interval $x\in [0,\pi)$ is transformed into the half-line $y\in [0,\infty)$. 
	Let 
	\begin{equation}\label{z}
		z=\frac{y}{\sqrt2}
	\end{equation} 
	and $q(z)=\operatorname{sech}^{1/2}(z)$. Then $\frac{q'}q = -\frac12\tanh z$,  and $\frac{q''}q = \frac14 - \frac34 \operatorname{sech}^2 z$.
	Note that $\frac{d}{dy} = \frac1{\sqrt2} \frac{d}{dz}$, and $m(y)=2^{1/4}q(z)$,  we obtain
	\begin{equation}\label{Vy}
		V(y) = \frac18 - \frac38 \operatorname{sech}^2 \left( \frac{y}{\sqrt2} \right).  
	\end{equation}
	Lemma \ref{lem_H^yg} follows by Equation \eqref{Vy} and \eqref{Schr}.
\end{proof}
Note that the spectrum $\sigma(L^x)$ of $L^x$ is same as the spectrum $\sigma(\bH^y)$ of $\bH^y$. We now study the properties of spectrum $\sigma(\bH^y)$ with initial conditions $y(0)=0$ and start with the discrete spectrum with the following Propositon \ref{prop:discrete_spectrum}.
\begin{prop}\label{prop:discrete_spectrum} For $\eps_1 = \frac12$,  the discrete spectrum of $\bH^y$ is empty, so is $L^x$. i.e. 
	\begin{equation}\label{eq:discrete_spectrum}
		\sigma_{\rm disc}(L^x)=\sigma_{\rm disc}(\bH^y) = \varnothing 
	\end{equation}
\end{prop}
\begin{proof}
	We transform Equation \eqref{H^yg} to a standard P\"oschl--Teller Hamiltonian.  Define  
	\begin{equation}\label{y2z}
		h(z) = g(y)=g(\sqrt2 z), 	\quad z=\frac{y}{\sqrt2}.
	\end{equation}
	So $g_{yy} = \frac12 h_{zz}$ and the equation \eqref{H^yg} becomes 
	\begin{equation}\label{Teller}
		-h_{zz} - \frac34 \operatorname{sech}^2 z\, h = \left( 2\lambda-\frac14 \right) h. 
	\end{equation}
	This is the classical P\"oschl--Teller operator 
	\begin{equation}\label{eq:PT_operator} 
	H^z_\nu = -\frac{d^2}{dz^2} - \nu(\nu+1) \operatorname{sech}^2 z 
	\end{equation}
	with parameter $ \nu(\nu+1)=\frac34$,  that is, $\nu=\frac12$. 
	Let $H^z_\nu$ acting on $L^2(\mathbb R)$. The discrete eigenvalues of $\bH^z_{\nu}$ are explicitly known \cite{18Flugge,19cooper}: 
	\begin{equation}\label{H_nu}
		H^z_\nu h_n = \mu_n h_n, \qquad \mu_n=-(\nu-n)^2, \quad  n=0,\ldots,\lfloor\nu\rfloor . 
	\end{equation}
	Since $\nu=\frac12$,  there exists exactly one bound state $\mu_0=-\frac14$ 
	and one can directly checks that  $h_0(z) = \operatorname{sech}^{1/2} z$
	meet Equation \eqref{H_nu} with $\nu=1/2$ and  $\mu_0=-1/4$.	Because $m(0)\neq0$, the boundary condition $f(0)=0$ is equivalent to $h(0)=0$. However, $h_0(0)=1$ and therefore $h_0(z)$ does not satisfy the boundary condition. 
	
	If $h$ is an $L^2$-eigenfunction on $[0,\infty)$ satisfying the Dirichlet condition $h(0)=0$, then 
	\[ \widetilde h(z) = \begin{cases} h(z), & z\ge0,\\ -h(-z), & z<0 \end{cases} \] 
	defines an odd $\(L^2(\mathbb R)\)$ function. Since the potential  $-\frac34\operatorname{sech}^2 z$ is even, one verifies that $\(\widetilde h\)$ satisfies the same eigenvalue equation on the whole line $(-\infty, +\infty)$.
	Since the whole-line operator possesses only the single even bound state $h_0$, no odd bound state exists. Therefore the half-line problem possesses no discrete spectrum.  
\end{proof}
We now study the essential spectrum of $L^x$ and prove Proposition \ref{prop:ess_spectrum}.
\begin{prop}\label{prop:ess_spectrum}
	The essential spectrum $\sigma_{ess}(\bH^y)$ of $\bH^y$ is $[\frac18,\infty)$, and so is $\sigma_{ess}(L^x)$, i.e.
	\begin{equation}\label{eq:ess_spectrum}
		\sigma_{ess}(\bH^y) = \sigma_{ess}(L^x) = [\frac18, \infty)
	\end{equation}
\end{prop}
\begin{proof}
	Since \[ V(y)-\frac18 = -\frac38 \operatorname{sech}^2 \left( \frac{y}{\sqrt2} \right) \in L^1([0,\infty)), \]
	therefore multiplication by $\(V(y)-1/8\)$ is a relatively compact perturbation of $Q := -\frac{d^2}{dy^2} +\frac18$:
	\[ 
	\bH^y = Q +  (V(y)-\frac18), 
	\] 
	Weyl's theorem on invariance of the essential spectrum under relatively compact perturbations (see, e.g., \cite[Chapter~9]{15Teschl} or \cite[Section~XIII.14]{Reed}), 
	\[ 
	\sigma_{\rm ess}(\bH^y) = \sigma_{\rm ess}(Q) =[\frac18,\infty\Bigr), 
	\]
	which implies Equation \eqref{eq:ess_spectrum}.
\end{proof}
By Proposition \ref{prop:discrete_spectrum}-\ref{prop:ess_spectrum}, we have
\begin{theo}\label{theorem_spectrum_singular}
The self-adjoint operators $C$, $L^x$, and $\bH^y$,
	with their corresponding domains,
	are unitarily equivalent.
	Their common spectrum is
	\begin{equation}\label{eq:spectrum_structure}
		\sigma(C)=\sigma(L^x)=\sigma(\bH^y)
		=\left[\frac18,\infty\right).
	\end{equation}
\end{theo}

\subsection{Continuous spectral representation}\label{subsub_CSP_2}
In this subsection,  we apply the classic spectrum theorem to derive the continuous-spectrum expansion that is analogue of the discrete expansion obtained in Theorem \ref{theo:4.4}. 

Throughout the rest of Section \ref{sect:singular}, $k>0$ denotes a positive number and $\lambda(k)=\frac18 +\frac12 k^2$.  
\begin{lem}\label{lem:5.6}
	Following  $\hat h_k(z)$ solves Equation \eqref{Teller} with condition $\hat h_k(0)=0$ for each  $\lambda\ge \frac18$.
	\begin{equation}\label{psi_k_new}
		\hat h_k(z) = Q_{1/2}^{ik}(0)\, P_{1/2}^{ik}(\tanh z) - P_{1/2}^{ik}(0)\, Q_{1/2}^{ik}(\tanh z). 
	\end{equation} 
	Here $P_\nu^\mu$ and $Q_\nu^\mu$ denote the associated Legendre functions of the first and second kind, respectively (see \cite{15Teschl}). $P_{1/2}^{ik}(0), Q_{1/2}^{ik}(0)$ are given by
	\[
	P_{1/2}^{ik}(0) = \frac{ 2^{ik}\sqrt{\pi} }{ \Gamma\!\left(\frac14-\frac{ik}{2}\right) \Gamma\!\left(\frac54-\frac{ik}{2}\right) }, \quad Q_{1/2}^{ik}(0) = -\sqrt{\pi}\,2^{ik-1} \frac{ \Gamma\!\left(\frac34+\frac{ik}{2}\right) }{ \Gamma\!\left(\frac54-\frac{ik}{2}\right) } \sin\!\left( \frac{\pi}{4} +\frac{i\pi k}{2} \right).
	\]
\end{lem}
\begin{proof}
	Let  $u:=\tanh z$ and $q(u):= \hat h(z) = \hat h(\tanh^{-1}u)$. We have 
	\[
	\frac{d}{dz} = (1-u^2)\frac{d}{du}, \quad \frac{d^2}{dz^2} = (1-u^2)^2\frac{d^2}{du^2} - 2u(1-u^2)\frac{d}{du}. 	
	\]
	Using $\operatorname{sech}^2 z=1-u^2$, \eqref{Teller} is equivalent to  
	\[
	(1-u^2)q_{uu} -2u q_u + \left[ \frac34 + \frac{k^2}{1-u^2} \right] q = 0.
	\]
	This is the associated Legendre equation with the parameter $(\nu,\mu)=(\frac12,ik)$. 
	Hence the general solution of Equation \eqref{Teller} is 
	\[
	\hat h_k(z) = A(k)P_{1/2}^{ik}(\tanh z) + B(k)Q_{1/2}^{ik}(\tanh z). 
	\]
	It is clear that $\hat h_k$ by Equation \eqref{psi_k_new} meets the boundary condition 
	$\hat h_k(0)=0$.
\end{proof}
Since $\hat h_k$ is a nontrivial solution
of Equation \eqref{Teller} satisfying
$\hat h_k(0)=0$, uniqueness of the
initial-value problem implies that $\eta(k):=\hat h_k'(0)\neq0$.  Let
\begin{equation}\label{eq:real_normalization}
	h_k(z)=\frac{\hat h_k(z)}{\eta(k)}, \qquad  h_k(0)=0, \quad \eta(0)=1.
\end{equation}
We now study the asymptotic property of $h_k(z)$ and prove the following proposition that identifies the asymptotic scattering normalization of the explicit solution $h_k$. 
\begin{theo}\label{theo:5.7}
Let $k>0$, and let $h_k(z)$ be defined by Equation \eqref{eq:real_normalization}. Then there exist functions $R(k)>0$ and $\delta(k)\in\mathbb R$, such that
	\begin{equation}\label{hk_app}
		h_k(z)=R(k)\sin(kz+\delta_{scat}(k))+o(1),\qquad z\to\infty,
	\end{equation}
	where $\delta_{scat}(k)=\frac{\pi}{2}-\delta(k)$. More precisely, there exist nonzero
	complex coefficients $C_+(k)$ and
	$C_-(k)$ such that
	\begin{equation}\label{h_k_z}
		h_k(z)
		=
		C_+(k)e^{ikz}
		+
		C_-(k)e^{-ikz}
		+
		o(1),
		\qquad z\to\infty,
	\end{equation}
	with
	\begin{equation}\label{eq:C_conjugate}
		C_-(k)=\overline{C_+(k)}.
	\end{equation}
	The scattering matrix is defined by $S(k):=\frac{C_-(k)}{C_+(k)}=e^{2i\delta(k)}$,	and satisfies$|S(k)|=1$. Furthermore, $R(k)=2|C_+(k)|$.
\end{theo}
\begin{proof}
	By Lemma \ref{lem:5.6}, the function
	$\hat h_k$ is a linear combination of
	the associated Legendre functions
	$P_{1/2}^{ik}(\tanh z)$ and
	$Q_{1/2}^{ik}(\tanh z)$. Using the connection formula
	\begin{equation}\label{Qik12}
		Q^{ik}_{1/2}(u)
		=
		\frac{\pi}{2i\sinh(\pi k)}
		\left[
		\cosh(\pi k)P^{ik}_{1/2}(u)
		-
		\frac{\Gamma(\frac32+ik)}
		{\Gamma(\frac32-ik)}
		P^{-ik}_{1/2}(u)
		\right],
	\end{equation}
we obtain
	\begin{equation}
		\hat h_k(z)
		=
		A_+(k)P^{ik}_{1/2}(\tanh z)
		+
		A_-(k)P^{-ik}_{1/2}(\tanh z),
	\end{equation}
	where
	\[
	A_+(k)
	=
	Q^{ik}_{1/2}(0)
	-
	\frac{\pi\cosh(\pi k)}
	{2i\sinh(\pi k)}
	P^{ik}_{1/2}(0), \quad 
	A_-(k)=\frac{\pi}{2i\sinh(\pi k)}
	\frac{\Gamma(\frac32+ik)}
	{\Gamma(\frac32-ik)}
	P^{ik}_{1/2}(0).
	\]
	By Equation \eqref{eq:real_normalization}, 
	\begin{equation}
		h_k(z)
		=
		\frac{A_+(k)}{\eta(k)}
		P^{ik}_{1/2}(\tanh z)
		+
		\frac{A_-(k)}{\eta(k)}
		P^{-ik}_{1/2}(\tanh z).
	\end{equation}
	Using the asymptotic formulas
\begin{equation}\label{eq:asymptotic formulas}
P^{ik}_{1/2}(\tanh z)
=
\frac{e^{ikz}}{\Gamma(1-ik)}
+o(1),
\quad 
P^{-ik}_{1/2}(\tanh z)
=
\frac{e^{-ikz}}{\Gamma(1+ik)}
+o(1), \quad z\to\infty,
\end{equation}
we obtain Equation \eqref{h_k_z} with
	\begin{equation}\label{C+-k}
		C_+(k)
		=
		\frac{A_+(k)}
		{\eta(k)\Gamma(1-ik)},
		\qquad
		C_-(k)
		=
		\frac{A_-(k)}
		{\eta(k)\Gamma(1+ik)}.
	\end{equation}
	Note $h_k$ is real-valued with the given initial conditions and real coefficients of Equation \eqref{Teller}. Taking complex conjugates of the
	asymptotic expansion gives
	\begin{equation}
		h_k(z)
		=
		\overline{C_+(k)}e^{-ikz}
		+
		\overline{C_-(k)}e^{ikz}
		+
		o(1).
	\end{equation}
	Comparing the coefficients of the
	independent oscillatory terms yields
	\begin{equation}
		C_-(k)=\overline{C_+(k)}.
	\end{equation}
 Define
	\begin{equation}
		f_\pm(z,k)=P_{1/2}^{\pm ik}(\tanh z).
	\end{equation}
By Equation \eqref{eq:asymptotic formulas}, one can directly verify that  $f_+$ and $f_-$ are linearly independent for $k>0$. Since $h_k \not\equiv 0$, By Equation \eqref{eq:C_conjugate} and \eqref{C+-k}, $C_+(k)\neq0$. 

Let $S(k)=\frac{C_-(k)}{C_+(k)}=\frac{\overline{C_+(k)}}{C_+(k)}$. It follows that
$|S(k)|=1$. Define $\delta(k)=-\arg C_+(k)$. Then $S(k)=e^{2i\delta(k)}$. Writing
$C_+(k)=|C_+(k)|e^{-i\delta(k)}$, we obtain
	\begin{eqnarray*}
		h_k(z)
		&=&
		|C_+(k)|e^{-i\delta(k)}e^{ikz}
		+
		|C_+(k)|e^{i\delta(k)}e^{-ikz}
		+o(1)
		\\
		&=&
		2|C_+(k)|\cos(kz-\delta(k))
		+o(1)
		\\
		&=&
		2|C_+(k)|
		\sin\left(
		kz+\frac{\pi}{2}-\delta(k)
		\right)
		+o(1).
	\end{eqnarray*}
Defining $R(k)=2|C_+(k)|,\delta_{scat}(k)=\frac{\pi}{2}-\delta(k)$, we obtain Equation \eqref{hk_app}.
\end{proof}

\subsection{Explicit spectral representation}\label{subsect:Explicit spectral representation}
In this subsection, we construct an explicit
spectral representation of the operator $C$.
The construction proceeds through a sequence
of unitary transformations connecting $C$
with the P\"oschl--Teller operator studied
in the preceding subsection.

We first introduce the shifted and rescaled
P\"oschl--Teller operator
\begin{equation}\label{eq:tilde_Hz}
	\widetilde{\bH}_{1/2}^z
	=
	\frac12 H_{1/2}^z+\frac18 I,
\end{equation}
where $H_{1/2}^z=-\frac{d^2}{dz^2}-\frac34\operatorname{sech}^2z$ acts on $L^2(0,\infty)$ with the Dirichlet boundary condition at $z=0$. Recall that the generalized eigenfunction
$h_k$ by Equation \eqref{eq:real_normalization} satisfies
\[
	H_{1/2}^z h_k=k^2h_k,
\qquad
h_k(0)=0,
\quad
h_k'(0)=1.
\]
Apply Equation \eqref{hk_app} and define 
\begin{equation}\label{tilde_h_k}
	\widetilde h_k(z)
	=
	\frac{h_k(z)}{R(k)}.
\end{equation}
Then $H_{1/2}^z\widetilde h_k=k^2\widetilde h_k$, and
\begin{equation}\label{eq:tilde_h_asymptotic}
	\widetilde h_k(z)
	=
	\sin(kz+\delta_{scat}(k))
	+o(1),
	\qquad z\to\infty.
\end{equation}
Consequently, by Definition \eqref{eq:tilde_Hz}, 
\begin{equation}\label{eq:tildehk}
\widetilde{\bH}_{1/2}^z
\widetilde h_k=\lambda(k)\widetilde h_k	
\end{equation}
We next introduce the generalized Fourier transform associated with $H_{1/2}^z$.
\begin{theo}\label{theo:U_spectral}
	Let $\widetilde h_k$ be defined
	by Equation \eqref{tilde_h_k}.
	Then the generalized Fourier transform
	\begin{equation}\label{eq:U_definition}
		(Uq)(k)
		=
		\sqrt{\frac2\pi}
		\int_0^\infty
		q(z)\widetilde h_k(z)\,dz
	\end{equation}
	initially defined for
	$q\in C_c^\infty(0,\infty)$
	extends uniquely to a unitary operator $U:L^2((0,\infty), dz)\longrightarrow L^2((0,\infty), dk)$. Its inverse is given by
	\begin{equation}\label{eq:U_inverse}
		(U^{-1}v)(z)
		=
		\sqrt{\frac2\pi}
		\int_0^\infty
		v(k)\widetilde h_k(z)\,dk,
	\end{equation}
	The integral is understood as the
	limit in $L^2((0,\infty),dz)$
	of the truncated spectral integrals
	over $0<k<N$, as $N\to\infty$. Furthermore,
	\begin{equation}\label{eq:U_diagonal}
		UH_{1/2}^zU^{-1}
		=
		M_{k^2},
	\end{equation}
	where $M_{k^2}$ denotes
	multiplication by $k^2$ on
	$L^2((0,\infty), dk)$.
\end{theo}
\begin{proof}
The potential $q(z)=-\frac34\operatorname{sech}^2z$ of $H^z_{1/2}$ is real-valued and satisfies $\int_0^\infty
(1+z)|q(z)|dz<\infty$. Thus it is a short-range potential. By Proposition \ref{prop:discrete_spectrum}, the Dirichlet half-line operator
	$H_{1/2}^z$ has no bound states. The standard eigenfunction expansion
	theorem for one-dimensional
	half-line Schr\"odinger operators
	with real short-range potentials
	therefore applies
	\cite{17Teschl}. In particular, the real
	normalized solution, which has unit asymptotic oscillation amplitude,
	provides a generalized Fourier transform with spectral measure $dk$. By Theorem \ref{theo:5.7} and Equation
	\eqref{eq:tilde_h_asymptotic},
	$\widetilde h_k$ has precisely
	this normalization. Consequently, the transform
	defined by Equation
	\eqref{eq:U_definition}
	extends to a unitary operator,
	with inverse given by
	Equation \eqref{eq:U_inverse}.
	Since $H_{1/2}^z\widetilde h_k=k^2\widetilde h_k$,
	the corresponding spectral
	representation diagonalizes
	$H_{1/2}^z$, giving
	Equation \eqref{eq:U_diagonal}.
\end{proof}

We now introduce remaining unitary transformations that helps us to establish desired Explicit spectral representation.

\begin{lem}\label{lem:remaining_untary_operators}
Let  $F$ be the Fourier-sine
transform in Proposition \ref{prop_4_2}. $G$ be the Liouville transformation defined in Equation \eqref{G}.  Define  $S:L^2((0,\infty), dy)\longrightarrow L^2((0,\infty), dz)$ as follows.
\begin{equation}\label{lem:S_conjugation}
	(Sg)(z)=2^{1/4}g(\sqrt2z).
\end{equation}
Then $F, G $ and $S$ are unitary, and $S\bH^yS^{-1}=\widetilde{\bH}_{1/2}^z$.
\end{lem}
\begin{proof} $F$ is unitary by its definition. We have
\begin{eqnarray*}
\|Gf\|_{L^2(dy)}^2&=&\int_0^\infty m(y)^2|f(x(y))|^2\,dy=\int_0^\pi |f(x)|^2\,dx,\\
\|Sg\|_{L^2(dz)}^2&=&\sqrt2\int_0^\infty |g(\sqrt2z)|^2 dz=\int_0^\infty |g(y)|^2 dy.
\end{eqnarray*}
So $G$ and $S$ are also unitary. 
	Recall that $\bH^y=
	-\frac{d^2}{dy^2}
	+\frac18
	-\frac38
	\operatorname{sech}^2
	\left(\frac{y}{\sqrt2}\right)
$.
We have
$S\left(-\frac{d^2}{dy^2}
\right)S^{-1}=-\frac12\frac{d^2}{dz^2}$ since $y=\sqrt2z$. Consequently,
\[		
S\bH^yS^{-1}=
		-\frac12\frac{d^2}{dz^2}
		+\frac18
		-\frac38\operatorname{sech}^2z=
		\frac12
		\left(
		-\frac{d^2}{dz^2}
		-\frac34\operatorname{sech}^2z
		\right)
		+\frac18I=\widetilde{\bH}_{1/2}^z.
\]
\end{proof}
We next summarize the relationships among the generalized eigenfunctions.
\begin{lem}\label{prop:operator_equivalences}
We have
\begin{equation}\label{eq:operator_equivalences}
		FCF^{-1}=L^x,  \quad GL^xG^{-1}= \bH^y, \quad S\bH^yS^{-1}= \widetilde{\bH}_{1/2}^z.
\end{equation}
For $k>0$, the corresponding generalized eigenvalues of $\bH^y, L^x, C$ are
\[
g_k=S^{-1}\widetilde h_k,\quad  f_k=G^{-1}g_k,\quad  \phi_k= F^{-1}f_k.
\]
The generalized eigenvalue equations are understood in the distributional spectral sense.
Define
\begin{eqnarray*}
	g_k(y)&=&2^{-1/4} \widetilde h_k(z),  \label{eq:g_k} \\
	f_k(x) &=& m(y)^{-1}g_k(y) =	2^{-1/4}\cosh^{1/2}\left(\frac{y}{\sqrt2}\right)g_k(y) .\label{eq:f_k}
\end{eqnarray*}
where $x,y,z$ are related by Equations \eqref{cosxy2} and \eqref{z}. 
Then
\begin{equation}\label{eq:generalized_eigen_equations}
		C\phi_k=\lambda(k)\phi_k,\quad
		L^xf_k=
		\lambda(k)f_k,\quad
		\bH^yg_k=
		\lambda(k)g_k,\quad
		\widetilde{\bH}_{1/2}^z
		\widetilde h_k=
		\lambda(k)\widetilde h_k.
\end{equation}
\end{lem}
\begin{proof}
The first identity in Equation \eqref{eq:operator_equivalences}   follow from  Proposition \ref{prop_4_2},  the second from the Liouville transformation in Lemma \ref{lem_H^yg}, and the third
 from Lemma \ref{lem:remaining_untary_operators}. The identities in Equation \eqref{eq:generalized_eigen_equations} follows from  Equation \eqref{eq:tildehk} and Equation \eqref{eq:operator_equivalences}.
\end{proof}
Define $W:=SGF$ and it is unitary since $F$, $G$, and $S$ are unitary. By Lemma \ref{prop:operator_equivalences},
\begin{equation}\label{eq:WCW}
WCW^{-1}=\widetilde{\bH}_{1/2}^z, \quad \phi_k=W^{-1}\widetilde h_k.
\end{equation}
The relationships among the operators are summarized by the following commutative diagram:
\begin{equation}\label{diag_1}
	\begin{tikzcd}[column sep=large]
		\ell^2
		\arrow[r,"F"]
		\arrow[d,"C"']
		&
		L^2((0,\pi), dx)
		\arrow[r,"G"]
		\arrow[d,"L^x"']
		&
		L^2((0,\infty), dy)
		\arrow[r,"S"]
		\arrow[d,"\bH^y"']
		&
		L^2((0,\infty), dz)
		\arrow[r,"U"]
		\arrow[d,"\widetilde{\bH}_{1/2}^z"']
		&
		L^2((0,\infty), dk)
		\arrow[d,"M_{\lambda(k)}"]
		\\
		\ell^2
		\arrow[r,"F"]
		&
		L^2((0,\pi), dx)
		\arrow[r,"G"]
		&
		L^2((0,\infty), dy)
		\arrow[r,"S"]
		&
		L^2((0,\infty), dz)
		\arrow[r,"U"]
		&
		L^2((0,\infty), dk)
	\end{tikzcd}
\end{equation}
\begin{lem}\label{prop:VCV^-1M_lambda}
	Define $V:=UW=USGF$.  Then $V$ is unitary and satisfies $VCV^{-1}=M_{\lambda(k)}$
\end{lem}
\begin{proof}
$V$ is unitary since $U$ and $W$ are unitary. By Equation \eqref{eq:WCW}, $WCW^{-1}=\widetilde{\bH}_{1/2}^z$. Therefore,
\[
	VCV^{-1}=
	UWCW^{-1}U^{-1}=
	U\widetilde{\bH}_{1/2}^zU^{-1}=
	U\left(
	\frac12H_{1/2}^z+\frac18I
	\right)U^{-1}=
	\frac12UH_{1/2}^zU^{-1}
	+\frac18I.
\]
By Equation \eqref{eq:U_diagonal}, $UH_{1/2}^zU^{-1}=M_{k^2}$. Consequently,
\[
VCV^{-1}=
\frac12M_{k^2}+\frac18I=
M_{\frac18+\frac{k^2}{2}}=
M_{\lambda(k)}.
\]
\end{proof}
We are ready to derive the continuous-spectrum analogue of Theorem \ref{theo:4.4}.
\begin{theo}\label{theo:represenation_singular}
Let $\widehat a_0(k)=(V\ba(0))(k)$ and $\widehat v_0(k)=(V\dot\ba(0))(k)$.
Then the solution of
\begin{equation}\label{eq:ddotba}
		\ddot\ba(t)+C\ba(t)=0
\end{equation}
admits the continuous spectral representation
	\begin{equation}\label{eq:continuous_solution}
	\ba(t)=
			\sqrt{\frac2\pi}
			\int_0^\infty
			\Bigg[\widehat a_0(k)
			\cos(\omega(k)t)+
			\frac{\widehat v_0(k)}
			{\omega(k)}
			\sin(\omega(k)t)
			\Bigg]
			\phi_k\,dk,
	\end{equation}
	where $\omega(k)=\sqrt{\lambda(k)}=\sqrt{\frac18+\frac{k^2}{2}}$. 
	The integral in Equation
	\eqref{eq:continuous_solution}
	is understood as the limit in
	$\ell^2$ of the truncated spectral
	integrals over $0<k<N$,
	as $N\to\infty$.
\end{theo}
\begin{proof}
	By Lemma \ref{prop:VCV^-1M_lambda}, $VCV^{-1}=M_{\lambda(k)}$. Applying $V$ to	Equation \eqref{eq:ddotba}, we obtain  
\[
\partial_t^2\widehat a(t,k) + \lambda(k)\widehat a(t,k)=0,
\]
where $\widehat a(t,k)=(V\ba(t))(k)$. For each $k>0$, this is a second-order scalar equation with solution
\begin{equation}\label{eq:hata}
\widehat a(t,k)=\widehat a_0(k)
\cos(\omega(k)t) +
\frac{\widehat v_0(k)}
{\omega(k)}
\sin(\omega(k)t).
\end{equation}
Applying $V^{-1}$ yields $\ba(t)=V^{-1}\widehat a(t)$. Since $V=UW$, we have $V^{-1}=W^{-1}U^{-1}$.
By Equation \eqref{eq:U_inverse},
\[
(U^{-1}\widehat a(t))(z)=
\sqrt{\frac2\pi}
\int_0^\infty
\widehat a(t,k)
\widetilde h_k(z) dk.
\]
Therefore,
\[
\ba(t)=W^{-1}U^{-1}\widehat a(t)=
\sqrt{\frac2\pi}
\int_0^\infty
\widehat a(t,k)
W^{-1}\widetilde h_k dk.
\]
Using Equation \eqref{eq:WCW}, $W^{-1}\widetilde h_k=\phi_k$. Consequently,
\[
\ba(t)=
\sqrt{\frac2\pi}
\int_0^\infty
\widehat a(t,k)\phi_k dk.
\]
Since $W^{-1}$ is unitary,
the generalized spectral inversion
is preserved under its action. Substituting Equation \eqref{eq:hata} for $\widehat a(t,k)$ gives Equation \eqref{eq:continuous_solution}.
\end{proof}

\subsection{Approximation of the continuous spectral solution by discrete spectral expansions}\label{subsub:Approximation}
We show that the continuous spectral solution in Section~\ref{subsect:Explicit spectral representation} can be approximated by discrete spectral solutions of nearby regular media. Set $\varepsilon_1=\frac12-\delta$, $0<\delta<\frac12$, and let $C_\delta$ denote the operator in Equation~\eqref{eq:C_definition} with this value of $\varepsilon_1$. Write $C_0$ for the critical operator. Under the Fourier-sine transform $F$ of Proposition~\ref{prop_4_2},
\begin{equation}\label{eq:54_Ldelta}
	FC_\delta F^{-1}=L_\delta^x=-\frac{d}{dx}\left(p_\delta(x)\frac{d}{dx}\right),\qquad p_\delta(x)=1+(1-2\delta)\cos x.
\end{equation}
For $\delta>0$, the operator has Dirichlet conditions at both endpoints; for $\delta=0$, the endpoint $x=\pi$ is limit-point, as established in Lemma~\ref{Endpoint classification}.

\begin{theo}\label{sub:prop:approx}
	Let $\ba^0,\bv^0\in\ell^2$ be fixed. For $\delta>0$, let $\{\lambda_n^{(\delta)},\bu_n^{(\delta)}\}_{n\ge1}$ be an orthonormal eigenbasis of $C_\delta$, and define its discrete spectral solution by
	\begin{equation}\label{eq:54_discrete}
		\ba_\delta(t)=\sum_{n=1}^\infty\left[c_n^{(\delta)}\cos\bigl(t\sqrt{\lambda_n^{(\delta)}}\bigr)+\frac{d_n^{(\delta)}}{\sqrt{\lambda_n^{(\delta)}}}\sin\bigl(t\sqrt{\lambda_n^{(\delta)}}\bigr)\right]\bu_n^{(\delta)},
	\end{equation}
	where $c_n^{(\delta)}=\langle\bu_n^{(\delta)},\ba^0\rangle$ and $d_n^{(\delta)}=\langle\bu_n^{(\delta)},\bv^0\rangle$. Let $\ba_0(t)$ be the continuous spectral solution of Equation~\eqref{eq:continuous_solution}, with the same initial data. Then, for each fixed $t\in\mathbb R$,
	\begin{equation}\label{eq:54_strong}
		\lim_{\delta\to0^+}\|\ba_\delta(t)-\ba_0(t)\|_{\ell^2}=0.
	\end{equation}
\end{theo}
\begin{proof}
	Consider the nonnegative closed quadratic forms
	\begin{equation}\label{eq:54_forms}
		q_\delta[f]=\int_0^\pi p_\delta(x)|f'(x)|^2\,dx,\qquad D(q_\delta)=H_0^1(0,\pi),\quad\delta>0.
	\end{equation}
	Let $q_0$ be the closure of the form $\int_0^\pi(1+\cos x)|f'|^2\,dx$ initially defined on $C_c^\infty(0,\pi)$. Its associated operator is the critical realization $L_0^x$. The identity
	\begin{equation}\label{eq:54_comparison}
		p_\delta=(1-2\delta)p_0+2\delta\ge(1-2\delta)p_0
	\end{equation}
	shows that, if $\delta_j\to0^+$ and $f_j\rightharpoonup f$ weakly in $L^2$ with bounded $q_{\delta_j}[f_j]$, then $f\in D(q_0)$ and
	\begin{equation}\label{eq:54_liminf}
		q_0[f]\le\liminf_{j\to\infty}q_{\delta_j}[f_j].
	\end{equation}
	Conversely, for every $f\in D(q_0)$, approximate $f$ in the $q_0$ form norm by functions in $C_c^\infty(0,\pi)$. Since $p_\delta\to p_0$ uniformly, a diagonal choice gives $f_\delta\to f$ in $L^2$ with
	\begin{equation}\label{eq:54_limsup}
		\limsup_{\delta\to0^+}q_\delta[f_\delta]\le q_0[f].
	\end{equation}
	Thus the forms converge in the sense of Mosco, and the associated operators satisfy $L_\delta^x\to L_0^x$ in the strong resolvent sense (see \cite{Kato}). Since $F$ is fixed and unitary, the same holds for $C_\delta\to C_0$.
	
	For fixed $t$, the functions $\cos(t\sqrt\lambda)$ and $\sin(t\sqrt\lambda)/\sqrt\lambda$ are bounded and continuous on $[0,\infty)$, with the latter assigned the value $t$ at $\lambda=0$. Strong resolvent convergence and functional calculus therefore imply
	\begin{equation}\label{eq:54_functional}
		\cos(t\sqrt{C_\delta})\ba^0\to\cos(t\sqrt{C_0})\ba^0,\qquad
		\frac{\sin(t\sqrt{C_\delta})}{\sqrt{C_\delta}}\bv^0\to\frac{\sin(t\sqrt{C_0})}{\sqrt{C_0}}\bv^0
	\end{equation}
	in $\ell^2$. The spectral representations in Sections~\ref{sect:simple_epsilon} and~\ref{subsect:Explicit spectral representation} identify these expressions with $\ba_\delta(t)$ and $\ba_0(t)$, respectively, proving Equation~\eqref{eq:54_strong}.
\end{proof}

\begin{cor}\label{cor:54_finite}
	Let $\ba_{\delta,N}(t)$ be the sum in Equation~\eqref{eq:54_discrete} restricted to $1\le n\le N$. For every fixed $t\in\mathbb R$ and every $\eta>0$, there exist $\delta>0$ and $N\in\mathbb N$ such that
	\begin{equation}\label{eq:54_finite_approx}
		\|\ba_{\delta,N}(t)-\ba_0(t)\|_{\ell^2}<\eta.
	\end{equation}
	More precisely, one may choose $N=N(\delta)$ sufficiently large so that $\ba_{\delta,N(\delta)}(t)\to\ba_0(t)$ in $\ell^2$ as $\delta\to0^+$.
\end{cor}
\begin{proof}
	By the triangle inequality,
	\begin{equation}\label{eq:54_error}
		\|\ba_{\delta,N}(t)-\ba_0(t)\|_{\ell^2}\le\|\ba_{\delta,N}(t)-\ba_\delta(t)\|_{\ell^2}+\|\ba_\delta(t)-\ba_0(t)\|_{\ell^2}.
	\end{equation}
	The second term tends to zero by Theorem~\ref{sub:prop:approx}. For each fixed $\delta>0$, completeness of the eigenbasis gives convergence of the first term to zero as $N\to\infty$. Choosing $N(\delta)$ so that the first term is at most $\delta$ proves the assertion. No truncation estimate uniform in $\delta$ is claimed.
\end{proof}
\section{Conclusion}
In this paper we developed a helicity-coupling spectral framework for Maxwell's equations with variable permittivity. The central result is an explicit representation of mode coupling in terms of two distinct components: the spectral structure of the dielectric medium and the geometric structure associated with helicity transformations. This formulation provides a direct description of how interactions among Fourier modes are generated by both the medium and the underlying geometry of the curl operator.

For periodic dielectric media, Maxwell's equations were reduced to an explicit infinite-dimensional operator problem. This representation made it possible to study the spectral properties of the system using methods from operator theory and Sturm-Liouville analysis. In the case of a single-frequency periodic permittivity, we obtained eigenvalue asymptotics, modal representations of solutions, and super-polynomial convergence of spectral approximations.

The framework also reveals a qualitative spectral transition at a critical dielectric profile. While regular media lead to a purely discrete spectrum, the critical case is characterized by a purely continuous spectrum and admits a corresponding continuous spectral representation. This demonstrates how variations in the dielectric structure can fundamentally alter the spectral behavior of the Maxwell system.

In summary, these results establish a new connection between helicity geometry, mode coupling, and spectral theory for Maxwell equations in periodic media. The framework developed in this paper provides a new analytical perspective on wave propagation in inhomogeneous electromagnetic media and suggests applications to photonic crystals, resonance phenomena, band-structure analysis, and more general variable-coefficient Maxwell systems.

\end{document}